\documentclass[10pt,reqno]{amsart}
\usepackage[T1]{fontenc}
\usepackage{lmodern}
\usepackage{amsmath,amssymb,amsthm}
\usepackage[letterpaper,textwidth=5.95in,textheight=8.86in,centering,headsep=15pt]{geometry}
\usepackage{booktabs}
\usepackage{xcolor}
\colorlet{revisionblue}{black}
\newcommand{\rev}[1]{{\color{revisionblue}#1}}
\usepackage{microtype}
\usepackage[hidelinks,bookmarksnumbered]{hyperref}
\hypersetup{pdftitle={On some geometric properties of almost complex manifolds},
  pdfauthor={Haojie Chen and Xiaolan Nie}}
\allowdisplaybreaks[1]

\newtheorem{thm}{Theorem}[section]
\newtheorem{cor}[thm]{Corollary}
\newtheorem{lem}[thm]{Lemma}
\newtheorem{prop}[thm]{Proposition}
\theoremstyle{definition}
\newtheorem{defn}[thm]{Definition}
\newtheorem{exam}[thm]{Example}
\theoremstyle{remark}

\numberwithin{equation}{section}

\newcommand{\R}{\mathbb R}
\newcommand{\C}{\mathbb C}
\newcommand{\Z}{\mathbb Z}
\newcommand{\ii}{\mathrm i}
\newcommand{\pa}{\partial}
\newcommand{\bp}{\bar\partial}
\newcommand{\na}{\nabla}
\newcommand{\ov}{\overline}
\newcommand{\Lie}{\mathcal L}
\newcommand{\Tc}{T^{1,0}M}
\newcommand{\Tb}{T^{0,1}M}
\newcommand{\LC}{\mathrm{LC}}
\newcommand{\id}{\mathrm{Id}}
\newcommand{\dvol}{\,dV_g}
\newcommand{\gJ}{\mathfrak g_J}
\newcommand{\hP}{H^0_{\bp}}
\newcommand{\hN}{H^0_{\bp_N}}
\newcommand{\hS}{H^0_h}
\DeclareMathOperator{\Aut}{Aut}
\DeclareMathOperator{\End}{End}
\DeclareMathOperator{\diag}{diag}
\DeclareMathOperator{\Ric}{Ric}
\DeclareMathOperator{\RePart}{Re}

\newcommand{\lra}{\longrightarrow}

\begin{document}

\title[Geometric properties of almost complex manifolds]
  {On some geometric properties of almost complex manifolds}
\author[H. Chen]{Haojie Chen}
\author[X. Nie]{Xiaolan Nie}
\address{Department of Mathematics, Zhejiang Normal University,
  Jinhua, Zhejiang 321004, China}
\email{chj@zjnu.edu.cn}
\email{nie@zjnu.edu.cn}
\date{}

\begin{abstract}
We study different types of holomorphic vector fields on almost complex manifolds. We prove that their spaces are finite-dimensional on compact manifolds and exhibit
a compact four-manifold whose Lie algebra of infinitesimal automorphisms has real dimension one. For real holomorphic
vector fields with nondegenerate zeros, we derive a Bott residue formula
with an explicit curvature term. We give conditions under which this term
vanishes and obtain a fixed-point formula for a class of non-Killing
real holomorphic vector fields. We prove a vanishing theorem for pseudoholomorphic sections and apply it to pseudoholomorphic vector fields. 
Finally, we give a geometric proof of the self-duality criterion for almost
Hermitian four-manifolds with pointwise constant Gauduchon holomorphic sectional
curvature.
\end{abstract}

\maketitle

\section{Introduction}\label{sec:intro}
 An almost complex manifold is a pair $(M, J)$, where $M$ is a smooth $2m$-dimensional manifold and $J$ is a smooth $(1, 1)$-tensor field satisfying $J^2=-\rev{\id}$. \rev{By the Newlander--Nirenberg theorem \cite{NN}, $J$ is integrable if and only if its Nijenhuis tensor $N_J$ vanishes, in which case $(M,J)$ is a complex manifold.} The study of almost complex manifolds \rev{is a classical subject} in differential geometry. It lies \rev{at the crossroads} of many branches of mathematics, such as complex analysis, symplectic geometry, algebraic geometry\rev{,} and mathematical physics. \rev{Much progress has been made} in recent years on the geometry of almost complex manifolds (for example, see \rev{\cite{Ca,CNT1,CNT2,CNT3,CZ1,CZ2,CW1,DLW,H1,HZ1,HZ2,LZ1}}). 

This note mainly concerns holomorphic vector fields \rev{on} almost complex manifolds. Throughout the paper, manifolds are smooth, connected, and without
boundary. Recall that on a compact complex manifold $(M, J)$, a real vector field $X$ \rev{generates a one-parameter group} of biholomorphisms of $M$ if and only if $\rev{\Lie_XJ=0}$. Such a vector field is called a real holomorphic vector field. Write $X=X^{1,0}+X^{0,1}$ with respect to the splitting $TM\otimes \mathbb C=T^{1,0}M\oplus T^{0,1}M$. It is not difficult to show that $X$ is real holomorphic if and only if $\bar{\partial}X^{1,0}=0$, \rev{i.e.,} $X^{1,0}$ is a holomorphic section of the holomorphic bundle $T^{1,0}M$ (see \rev{\cite{M}} or Proposition~\rev{\ref{t3.1}}). \rev{Thus the space} of real holomorphic vector fields forms a complex Lie algebra\rev{,} and the automorphism group of $(M,J)$ is a complex Lie group \rev{\cite{BM,Z}}. 

\rev{Even when $J$ is not integrable,} there is a $\bar{\partial}$ operator acting on \rev{sections of} $T^{1,0}M$\rev{,}
\[ \rev{\bp:\Gamma(M,\Tc)\lra\Gamma(M,\Lambda^{0,1}M\otimes\Tc),} \]
where $\Lambda^{0,1}M$ is the bundle of \rev{$(0,1)$-forms}. It is the natural pseudoholomorphic structure on $T^{1,0}M$ induced by $J$ (see \rev{Section~\ref{sec:fields}} or \cite{CZ1}) and is also called the \rev{Cauchy--Riemann} operator of $J$ in \rev{the} literature. The Nijenhuis tensor of 
$J$ induces an operator $\bar{N}: T^{1,0}M\longrightarrow \Lambda^{0,1}M\otimes T^{1,0}M$ which is defined by 
$$\bar{N}(U)(\bar W)=N_J(\bar U,\bar W)=4[\bar U,\bar W]^{1,0}\rev{,}$$ 
where $U,W\in \Gamma(M, T^{1,0}M)$. $\bar{N}$ is a \rev{conjugate-linear} operator by definition. 
On an almost complex manifold $(\rev{M},J)$, we call a real vector field $X$ \textbf{real
holomorphic} if $\Lie_XJ=0$ and write
\[
  \gJ=H^0(M,TM)=\{X\in\Gamma(TM):\Lie_XJ=0\}.
\]
For general $J$, we show \rev{in Proposition~\ref{t3.1}} that a real vector field $X$ is real holomorphic ($\rev{\Lie_XJ=0}$) if and only if its \rev{$(1,0)$-part} $X^{1,0}$ satisfies \begin{align}\label{eq1}
\bar{\partial}X^{1,0}-\dfrac{1}{4}\bar{N}(X^{1,0})=0.\end{align}
\rev{Writing} $\bp_N=\bp-\dfrac{1}{4}\bar{N}$, we \rev{make the following definitions for $(1,0)$-vector fields.}
\begin{defn}
Let $(M, J)$ be an almost complex manifold. A \rev{$(1,0)$-vector field} $\xi$ is called \textbf{real holomorphic} if $\bp_N \xi=0$. \rev{It} is called \textbf{pseudoholomorphic} if $\bp \xi=0$. \rev{It} is called \textbf{strongly holomorphic} if it is both real holomorphic and pseudoholomorphic.
\end{defn}
If $J$ is integrable, \rev{the three definitions coincide with the usual definition of a holomorphic vector field.} For general $J$, we prove \rev{the following.}
\begin{thm}\label{thm:spaces}
Let $(M,J)$ \rev{be} a compact almost complex manifold. Then the real vector space $\gJ$ and the complex vector
spaces of pseudoholomorphic and strongly holomorphic vector fields are
\rev{finite-dimensional}. The real dimension of $\gJ$ can be odd, even in
real dimension four.
\end{thm}
We prove \rev{finite dimensionality using the Hodge theory of almost complex manifolds as in \cite{CZ1}}. With this result, we give a local proof of the \rev{theorem of Boothby, Kobayashi, and Wang} \cite{BKW} in \rev{Section~\ref{sec:fields}}. In Section~\ref{sec:examples} we compute \rev{the three spaces} on
the Kodaira--Thurston surface and on two families of \rev{four-dimensional solvmanifolds}.
In the last family, the infinitesimal automorphisms generate translations
along a circle\rev{, and their Lie algebra has real dimension one}.

The Bott residue formula \rev{\cite{Bott}} is a fundamental tool for \rev{studying} holomorphic vector fields on compact complex manifolds. It relates \rev{local data at the zeros} of holomorphic vector fields to the topology of the \rev{manifold}. The formula has been generalized to \rev{real holomorphic vector fields that are Killing with respect to some almost Hermitian metric on an almost complex manifold} (see \rev{\cite{AB,Li, LLiu}}). In \rev{Section~\ref{sec:bott}}, we study \rev{the} Bott residue formula for real holomorphic vector fields \rev{that need not be Killing}. Assume that $P$ is a symmetric homogeneous polynomial \rev{of degree $d\leq m$ in $m$ variables}. \rev{Let $x_1,\ldots,x_m$ be} the Chern roots of $T^{1,0}M$ so that $P(x_1,\rev{\ldots},x_m)$ is a \rev{cohomology class of degree $2d$} on $M$. \rev{We denote it by} $P(\Tc)$. Let \rev{$Z(X)$} be the zero set of a real holomorphic vector field $X$. For \rev{$p\in Z(X)$}, \rev{the linearization $A_p$ is} an endomorphism of $T^{1,0}_pM$ (see \rev{Section~\ref{sec:bott}}). \rev{Write $P(A)=P(\lambda_1,\ldots,\lambda_m)$, where the $\lambda_i$ are the eigenvalues of $A$ counted with multiplicity.} We prove the following\rev{.}
\begin{thm}
Let $(M,J)$ be a compact almost complex manifold. Assume \rev{that} $X$ is a real holomorphic vector field with nondegenerate zeros. Then for any symmetric homogeneous polynomial $P$ \rev{of degree $d\leq m$ in $m$ variables}, we have 
\begin{equation}\label{eq:intro-bott}
 \big\langle P(\Tc),[M]\big\rangle
   =\sum_{p\in \rev{Z(X)}}\frac{P(A_p)}{\det_{\C}A_p}
       +\int_{M\setminus \rev{Z(X)}}P\left(\frac{\ii}{2\pi}\widehat F\right)\rev{,}
\end{equation}
where $\widehat F$ is the curvature \rev{of the connection \eqref{eq:adapted} on $\Tc$ over $M\setminus Z(X)$}.
\end{thm}
The last integral vanishes in the integrable case and when the flow preserves an
almost Hermitian metric \rev{(see \cite{AB,Li} and Corollary~\ref{cor:pure})}. \rev{For $d<m$, see Theorem \ref{thm:bott}.} We obtain the following simplification by varying
the infinitesimal generator.

\begin{thm}\label{thm:torus}
Suppose a torus acts on a compact almost complex manifold $(M,J)$
preserving $J$. Let $Y$ and $Z$ be infinitesimal generators of this
action. If $X=Y+JZ$ is real holomorphic and all its zeros are
nondegenerate, then \rev{for every symmetric homogeneous polynomial $P$ of degree $m$ in $m$ variables,}
\[
  \big\langle P(\Tc),[M]\big\rangle
     =\sum_{p\in \rev{Z(X)}}\frac{P(A_p)}{\det_{\C} A_p}.
\]
For a homogeneous symmetric polynomial of degree less than $m$, the sum is zero.
\end{thm}

The flow of $X$ in Theorem~\ref{thm:torus} need not preserve any
Riemannian metric. Example~\ref{ex:nonkilling} illustrates this on a
nonintegrable six-manifold. The example also shows why one must
distinguish the torus action used in the proof from the flow of $X$. Whether the integral in \eqref{eq:intro-bott} always vanishes for real
holomorphic fields with nondegenerate zeros remains unresolved here.

Next, we study vanishing theorems for pseudoholomorphic sections \rev{and, in particular, for} pseudoholomorphic vector fields. Let $(M,J,g)$ be an almost Hermitian
manifold. Let $E$ be a complex vector
bundle with a pseudoholomorphic structure and a Hermitian metric. \rev{Let}
$F^E$ \rev{denote} the curvature of the associated Chern connection and \rev{set}
$K_E=\ii\rev{\Lambda F^E}$\rev{, where $\Lambda$ denotes contraction with the fundamental form of $g$.} We prove \rev{the following.}
\begin{thm}\label{thm:vanish}
Let $(M,J,g)$ be a compact almost Hermitian manifold. If $K_E$ is
negative semidefinite everywhere, every pseudoholomorphic section of
$E$ is parallel. If $K_E$ is also negative definite at one point, every
such section vanishes. In particular, the conclusions hold for
pseudoholomorphic vector fields under the corresponding assumptions on
the second \rev{Chern--Ricci} curvature.
\end{thm}
For Hermitian holomorphic vector bundles over compact Hermitian manifolds, the corresponding vanishing theorem is due to Kobayashi-Wu \cite{KW}. Liu-Yang \cite{LY1} subsequently extended this result to arbitrary metric connections on vector bundles over compact Hermitian manifolds. When $E$ is a complex line bundle, a related vanishing result assuming $[\omega]^{m-1}\cdot c_1(E)<0$ for a $J$-compatible symplectic form $\omega$ is derived in \cite{CZ2}.  Our proof relies on a pointwise Bochner formula and the strong maximum principle and does not require the integrability of the almost complex structure. We also derive vanishing theorems for $\Lambda^qE, q>1$ in section 5.

Finally, we study \rev{the} holomorphic sectional curvature of almost Hermitian \rev{four-manifolds}. Given an almost Hermitian manifold $(M,J,g)$, there is a one-parameter family of canonical Hermitian connections $\nabla^t$ introduced by Gauduchon \rev{\cite{G}}, \rev{which includes} the Chern connection $\nabla^c$, the \rev{connection $\na^{-1}$ (the Strominger--Bismut connection when $J$ is integrable),} and the Lichnerowicz connection \rev{$\na^\ell$}. The \rev{last is obtained by orthogonally projecting} the Levi-Civita connection \rev{$\na^\LC$ onto} the bundle $T^{1,0}M$ \rev{and extending by conjugation}. \rev{It is} also known as the associated connection \rev{\cite{GK}} or the induced Levi-Civita connection \rev{\cite{LY}}. For any $t\in \mathbb R$, the Gauduchon connection is defined by
\[
 \nabla^t=\frac{1+t}{2}\nabla^c+\frac{1-t}{2}\rev{\na^{-1}}=t\na^c+(1-t)\rev{\na^\ell}.
\]
In particular, $\nabla^1=\nabla^c$, \rev{$\na^{-1}=2\na^\ell-\na^c$}, and \rev{$\nabla^0=\na^\ell$} (see also \rev{\cite{ZZ2}}). \rev{Following the work of Zhao and Zheng \cite{ZZ2} on Hermitian manifolds, we define} the two-parameter \rev{family of} canonical connections
\begingroup\color{revisionblue}
\begin{equation}\label{eq:family}
 \textcolor{black}{D^t_s=(1-s)\nabla^t+s}\na^\LC
\end{equation}
\endgroup
for any $(t, s)\in \mathbb R^2$. \rev{This family lies in the affine span of} the Levi-Civita connection and the \rev{Gauduchon connections} $\nabla^t$. Note that $D^t_1\equiv\rev{\na^\LC}$ and $D^t_0=\nabla^t$. A fundamental geometric question is to \rev{characterize almost} Hermitian manifolds with constant or pointwise constant holomorphic sectional curvature for \rev{a fixed} connection $D^t_s$ \rev{(see \cite{B,BG,CN1,CZ3,LU})}. For almost Hermitian \rev{four-manifolds}, we prove the following.
\begin{thm}\label{t1.6}
Let $(M^4,J,g)$ be an almost Hermitian \rev{four-manifold}. If the holomorphic sectional
curvature of $D^t_s$ is pointwise constant for some fixed $(t,s)\in\R^2$,
then $g$ is self-dual with respect to the orientation induced by $J$.
\end{thm}

\rev{For $s=1$, this recovers the Levi-Civita case studied by Koda \cite{Koda} and by Kim, Kim, and Jun \cite{KKJ}.} Related work on self-dual Hermitian surfaces
and on Ricci curvatures appears in \rev{\cite{ADM,LY}}.
The two-parameter
statement for Hermitian surfaces was obtained in \cite{CN1}.
Here we \rev{give} a \rev{different geometric} proof in \rev{Section}~\ref{sec:sd}. The change of connection
adds a Hermitian quadratic form on unit vectors. Its values on two
orthogonal complex lines add up to its trace, so it disappears from
the part of the curvature that detects the anti-self-dual Weyl tensor.

The structure of the paper is as follows. In \rev{Section~\ref{sec:fields}}, we give some \rev{background and fix notation} on almost complex manifolds. \rev{In the same section,} we introduce the \rev{three types of holomorphic vector fields} on an almost complex \rev{manifold} and discuss properties of their spaces. In \rev{Section~\ref{sec:examples}}, we \rev{compute these spaces in} three explicit classes of examples. In \rev{Section~\ref{sec:bott}}, we study the Bott residue formula for real holomorphic \rev{vector fields} with nondegenerate zeros. \rev{Section~\ref{sec:bochner} gives a Bochner formula and proves Theorem~\ref{thm:vanish}.} In \rev{Section~\ref{sec:sd}}, we \rev{study the holomorphic sectional curvature of the two-parameter family $D^t_s$ on almost Hermitian four-manifolds} and prove Theorem~\ref{t1.6}.

\section{Almost complex structures and infinitesimal automorphisms}
\label{sec:fields}
Let $(M,J)$ be an almost complex manifold. \rev{Write} $TM$ and $T^*M$ \rev{for} the real tangent and cotangent bundles of $M$. Let $T^{1,0}M, T^{0,1}M$ be the \rev{$\ii$- and $-\ii$-eigenbundles of $J$ in $TM\otimes_\R\C$, respectively}. Let $\Lambda^{1,0}M, \Lambda^{0,1}M$ be the \rev{corresponding subbundles of $T^*M\otimes_\R\C$, dual to $T^{1,0}M$ and $T^{0,1}M$, respectively}.
Let $E$ be a complex vector bundle over $M$. Denote \rev{by} $\Gamma(M,E)$ the space of smooth sections of $E$ and \rev{by} $\Lambda^{0,1}M\otimes E$ the tensor product \rev{over $\C$}.
\begin{defn}[\cite{CZ1}]
A pseudoholomorphic structure on $E$ is a \rev{complex-linear} differential operator $\bp: \Gamma(M,E)\lra \Gamma(M,\Lambda^{0,1}M\otimes E)$ \rev{that} satisfies $$\bp(fs)=\bp f\otimes s+f\bp s,$$ where $s\in \Gamma(M,E)$ and $f$ is \rev{a smooth complex-valued function on} $M$.
\end{defn}
Given a pseudoholomorphic structure on $E$, there is an associated pseudoholomorphic structure on its dual vector bundle $E^*$ defined as follows. For any section $s^*\in \Gamma(\rev{M}, E^*)$ and any section $s'\in \Gamma(\rev{M}, E)$, define
\begin{align*} (\bp s^*)(s')=\bp (s^*(s'))-s^*(\bp s'). \end{align*}
It is straightforward to verify that $\bp$ satisfies the Leibniz rule on $E^*$ \rev{and hence defines a pseudoholomorphic structure.} 

There is a canonical pseudoholomorphic structure on $\Lambda^{1,0}M$ induced by the exterior \rev{derivative} $d$ and $J$. 
\rev{Let} $\Lambda^{p,q}M$ \rev{be} the bundle of \rev{$(p,q)$-forms} and $\pi^{p,q}: \Lambda^k (T^*M\otimes_{\mathbb R} \mathbb C)\lra \Lambda^{p,q}M$ \rev{be} the projection, where $k=p+q$. Then the exterior \rev{derivative} induces natural operators $$\pa=\pi^{p+1,q}\circ d: \Gamma(M, \Lambda^{p,q}M)\lra \Gamma(M, \Lambda^{p+1,q}M)$$ and $$\bar{\pa}=\pi^{p,q+1}\circ d:\Gamma(M, \Lambda^{p,q}M)\lra \Gamma(M, \Lambda^{p,q+1}M).$$ If $J$ is integrable, $d=\pa+\bp$. In general, \rev{this equality need not hold.} When $(p,q)=(1,0)$, we have $\bar{\pa}: \Gamma(M, \Lambda^{1,0}M)\lra \Gamma(M, \Lambda^{1,1}M)$. \rev{Under the identification $\Lambda^{1,1}M\cong\Lambda^{0,1}M\otimes\Lambda^{1,0}M$ given by $\gamma\mapsto(\bar W\mapsto\gamma(\bar W,\cdot))$, this operator defines} a pseudoholomorphic structure on $\Lambda^{1,0}M$. Since $T^{1,0}M=(\Lambda^{1,0}M)^*$, \rev{dualization gives} a pseudoholomorphic structure on $T^{1,0}M$, $$\bar{\pa}: \Gamma(M, T^{1,0}M)\lra \Gamma(M, \Lambda^{0,1}M\otimes T^{1,0}M).$$
The pseudoholomorphic structure on $T^{1,0}M$ is also called the \rev{Cauchy--Riemann operator in the literature}. We can describe the operator explicitly as follows. Let \rev{$\alpha$ be a local $(1,0)$-form and let $U,W$ be local sections of $\Tc$.} Then 
$$\bp\alpha(\bar W,U)=d\alpha(\bar W,U)=\bar W\rev{\bigl(\alpha(U)\bigr)}-\alpha([\bar W,U]^{1,0}).$$  Dualizing gives
\begin{equation}\label{eq:bracket}
  (\bp U)(\bar W)=[\bar W,U]^{1,0}.
\end{equation}
We use the convention
\begin{equation}\label{eq:nijenhuis}
 N_J(X,Y)=[X,Y]+J[JX,Y]+J[X,JY]-[JX,JY].
\end{equation}
Complex bilinear extension yields
\[
 N_J(U,\bar W)=0,\qquad
 N_J(U,W)=4[U,W]^{0,1},\qquad
 N_J(\bar U,\bar W)=4[\bar U,\bar W]^{1,0}.
\]
Recall \rev{that} $\bar{N}(U)(\bar W)=N_J(\bar U,\bar W)= 4[\bar U,\bar W]^{1,0}$. \rev{Thus $\bar N$ is conjugate-linear, since} $\bar N(fU)=\bar f\,\bar N(U)$. Write $\hN(M,\Tc)=\ker\bp_N$, where $\bp_N=\bp-\dfrac{1}{4}\bar{N}$\rev{. We have the following proposition.}

\begin{prop}\label{t3.1}
The map
$X\mapsto X^{1,0}$ identifies $\gJ$ with $\hN(M,\Tc)$ as real vector
spaces. Its inverse is $\xi\mapsto\xi+\bar\xi$. For $X\in\gJ$, the
field $X^{1,0}$ is strongly holomorphic if and only if $JX\in\gJ$.
\end{prop}

\begin{proof}
A real vector field $X$ preserves $J$ exactly when
$[X,\bar W]^{1,0}=0$ for every $W\in\Gamma(\Tc)$. Writing
$X=\xi+\bar\xi$ and using \eqref{eq:bracket}, we get
\[
 (\bp_N\xi)(\bar W)
    =[\bar W,\xi]^{1,0}-[\bar\xi,\bar W]^{1,0}
    =-[X,\bar W]^{1,0}.
\]
For the second assertion, $(JX)^{1,0}=\ii\xi$ and
$\bp_N(\ii\xi)=\ii(\bp\xi+\tfrac14\bar N(\xi))$.
Together with $\bp_N\xi=0$, this gives the claim.
\end{proof}

\rev{Write} $\hP(M,\Tc)=\ker \bp$. Thus the space
\[
 \hS(M,\Tc)=\hP(M,\Tc)\cap\hN(M,\Tc)
            =\ker\bp\cap\ker\bar N
\]
is the largest complex vector subspace of $\hN(M,\Tc)$. In complex
dimension two, a nonzero alternating map
$\Lambda^2 T_p^{0,1}M\to T_p^{1,0}M$ has trivial contraction kernel.
Consequently, if $N_J$ is nonzero on a dense set in a four-manifold,
every strongly holomorphic vector field vanishes.

\subsection{Finite dimensionality}
Fix an almost Hermitian metric $g$ and use the induced metrics on all
tensor bundles. We extend $g$ complex bilinearly and use
$h(U,V)=g(U,\bar V)$ on $\Tc$. Hermitian inner products are linear
in the first variable. For a real-linear operator, formal adjoints are
taken with respect to the real part of the $L^2$ inner product.

\begin{prop}\label{t3.3}
On a compact almost complex manifold the operators $\bp$ and $\bp_N$
on $\Gamma(\Tc)$ have finite-dimensional kernels over $\C$ and $\R$,
respectively.
\end{prop}

\begin{proof}
For a nonzero real covector $\alpha$, the symbol of either operator
is $u\mapsto\alpha^{0,1}\otimes u$, up to the conventional factor
$\ii$. It is injective since $|\alpha^{0,1}|^2=|\alpha|^2/2$.
Equivalently, the two operators
\[
 \Delta=\bp^*\bp,\qquad
 \Delta_N=\Delta-\tfrac14(\bp^*\bar N+\bar N^*\bp)
                   +\tfrac1{16}\bar N^*\bar N
\]
are elliptic with the same principal symbol on the underlying real
bundle. For $D=\bp$ or $\bp_N$, the equality
$\rev{\RePart}(D^*Du,u)_{L^2}=\|Du\|_{L^2}^2$ identifies $\ker D$ with
$\ker D^*D$. Elliptic theory on a compact manifold gives the result.
The argument for $\bp$ applies to any pseudoholomorphic bundle
\cite{CZ1}.
\end{proof}

Propositions~\ref{t3.1} and~\ref{t3.3} prove the finite-dimensionality
assertions of Theorem~\ref{thm:spaces}. The example in
Section~\ref{sec:odd} will complete its proof.

\subsection{The automorphism group}
Finite dimensionality of the infinitesimal symmetries suggests a local
parametrization of the group by flows. To justify this parametrization
we apply the implicit function theorem to an elliptic equation.

\begin{cor}[Boothby--Kobayashi--Wang \cite{BKW}]\label{cor:aut}
For compact $M$, the group
$\Aut(M,J)=\{f\in\operatorname{Diff}(M):f^*J=J\}$, with the smooth
topology, is a finite-dimensional Lie group. Its infinitesimal
transformations are the fields in $\gJ$.
\end{cor}

\begin{proof}
Fix an integer $k\geq 2$ and $0<\alpha<1$. Use the Riemannian
exponential map to write a $C^{k,\alpha}$ diffeomorphism near the
identity as $f_v(x)=\exp_x v(x)$. The map
\[
   \mathcal F(v)=f_v^*J-J
\]
is smooth from a neighborhood of zero in $C^{k,\alpha}(TM)$ to
$C^{k-1,\alpha}(\End TM)$, since it is a smooth function of the first
jet of $v$. Its derivative at zero is $Lv=\Lie_vJ$.
The symbol of $L$ at a real covector $\beta$ sends $v$ to the map
$w\mapsto\beta(w)Jv-\beta(Jw)v$ and is injective when $\beta\ne0$.
Thus $L^*L$ is elliptic and its kernel is $K=\gJ$.

Let $\Pi$ be the $L^2$ projection onto $K$. Consider the map
\[
       v\longmapsto\bigl(\Pi v,L^*\mathcal F(v)\bigr)
       \quad\text{with values in}\quad
       K\times\bigl(C^{k-2,\alpha}(TM)\cap K^\perp\bigr).
\]
Its derivative at zero is $(\Pi,L^*L)$, an isomorphism by the
Fredholm alternative and Schauder estimates. Hence a small solution of
$L^*\mathcal F(v)=0$ is uniquely determined by $\Pi v$.

For $u\in K$ near zero, let $f_{v(u)}$ be the time-one flow of $u$.
It preserves $J$, and $u\mapsto\Pi v(u)$ has derivative $\id_K$ at
zero. These flows therefore realize all sufficiently small values of
$\Pi v$. Uniqueness shows that they exhaust the automorphisms near
the identity. The flow depends smoothly on $(u,x)$, and the inverse
chart is obtained by projecting $v$ and inverting $u\mapsto\Pi v(u)$.
This gives the smooth topology on the chart. Composition and inversion
are smooth in these finite-dimensional parameters, as is conjugation
by any fixed automorphism. Translation of the chart gives the asserted
Lie group structure.
\end{proof}

\section{Three compact four-manifolds}\label{sec:examples}

We compute the two kernels in a global frame $V_1,V_2$ of $\Tc$.
In each example we write $\xi=fV_1+gV_2$, with $f$ and $g$
complex-valued functions. We use two elementary facts. First, if
$\bp f=0$ on a compact connected almost complex manifold, then $f$ is
constant. Indeed, the real and imaginary parts satisfy the scalar
elliptic equation $\ii\Lambda\pa\bp u=0$, since
$\pa\bp+\bp\pa=0$ on functions. Second, a constant directional
derivative of a periodic function has zero average and hence vanishes.
This observation applies to complex linear combinations of constant
vector fields on a torus as well.

\subsection{The Kodaira--Thurston surface}\label{kt}
Let $H$ be the real Heisenberg group with product
\[
  (x,y,z)(x',y',z')=(x+x',y+y',z+z'+xy')
\]
and let $\Gamma$ be its integer subgroup. On
$M=(\R/\Z)\times(\Gamma\backslash H)$ use the invariant fields
\[
  e_1=\pa_t,\quad e_2=\pa_x,\quad
  e_3=\pa_y+x\pa_z,\quad e_4=\pa_z .
\]
The only nonzero bracket up to skew-symmetry is $[e_2,e_3]=e_4$.
For $a\in\R\setminus\{0\}$, set $J_ae_1=e_2$ and
$J_ae_3=a^{-1}e_4$. This family also arises in the study of harmonic
forms \rev{\cite{HZ2}}. Put
\[
 V_1=\tfrac12(e_1-\ii e_2),\qquad
 V_2=\tfrac12(e_3-\ii a^{-1}e_4).
\]
The dual coframe is $\varphi^1=dt+\ii\,dx$,
$\varphi^2=dy+\ii a(dz-x\,dy)$. We have
$[V_1,V_2]=\tfrac a4(V_2-\bar V_2)$, so $J_a$ is nowhere integrable.
By \eqref{eq:bracket},
\begin{align*}
 \bp V_1&=-\tfrac a4\bar\varphi^2\otimes V_2,&
 \bp V_2&=-\tfrac a4\bar\varphi^1\otimes V_2,\\
 \bar N(V_1)&=-a\bar\varphi^2\otimes V_2,&
 \bar N(V_2)&=a\bar\varphi^1\otimes V_2 .
\end{align*}

For a pseudoholomorphic field the equations are
\begin{equation}\label{eq:kt-p}
 \bp f=0,\qquad \bar V_2g=\tfrac a4 f,\qquad
 \bar V_1g=\tfrac a4g .
\end{equation}
The first makes $f$ constant. Averaging the second over the
$(y,z)$-torus gives $f=0$. The operator
$4V_2\bar V_2=(\pa_y+x\pa_z)^2+a^{-2}\pa_z^2$
is elliptic on this torus, so $g$ depends only on $t,x$ and has
period one in both variables. On the Fourier mode
$e^{2\pi\ii(kt+\ell x)}$, $\bar V_1$ acts by $\pi(\ii k-\ell)$.
The last equation in \eqref{eq:kt-p} gives
\[
 \hP(M,\Tc)=
 \begin{cases}
    \C\,e^{-2\pi\ii r x}V_2 &\text{if }a=4\pi r,\quad r\in\rev{\Z\setminus\{0\}},\\
    \{0\} &\text{if }a\notin 4\pi\Z .
 \end{cases}
\]

For a real holomorphic field, \eqref{eq1} gives
\begin{equation}\label{eq:kt-r}
 \bp f=0,\qquad \bar V_2g=\tfrac a4(f-\bar f),\qquad
 \bar V_1g=\tfrac a4(g+\bar g).
\end{equation}
The same averaging argument shows that $f$ is a real constant and
$g=g(t,x)$. Write $g=u+\ii v$ with $u,v$ real. The last equation
becomes
\[
 u_t-v_x=au,\qquad v_t+u_x=0 .
\]
It follows that $u_{tt}+u_{xx}=a u_t$. Multiplication by $u$ and
integration over the torus show that $u$ is constant. The first
equation then gives $u=0$ by integration, and $v$ is constant.
Thus
\[
 \hN(M,\Tc)=\R V_1\oplus\R\,\ii V_2,\qquad
 \gJ=\R e_1\oplus\R e_4 .
\]
In particular, the jumps in $\dim_{\C}\hP(M,\Tc)$ do not change
the dimension of the symmetry algebra. 

\subsection{A solvmanifold with no infinitesimal automorphisms}
\label{sec:solv}
We use the solvmanifolds described in \cite{CNT3}. Let
$-1<\lambda<-\tfrac12$ and put
\[
 \phi(t)=\diag(e^{\lambda t},e^t,e^{-(1+\lambda)t}),
 \qquad G_\lambda=\R^3\rtimes_\phi\R .
\]
\rev{Choose $\lambda$ in this interval together with} $t_0\ne0$ and $P\in\operatorname{GL}(3,\R)$ so that
$A=P^{-1}\phi(t_0)P\in\operatorname{SL}(3,\Z)$. Then
$\Gamma=P\Z^3\rtimes t_0\Z$ is a lattice. For instance, the polynomial
$r^3-6r^2+5r-1$ has roots
$0<\alpha_3<\alpha_2<1<\alpha_1$, as is seen by testing
$0,1/3,1,6$. Take $t_0=\log\alpha_1$ and
$\lambda=\log\alpha_3/\log\alpha_1$. \newpage 

\noindent The product of the roots is one,
so $\lambda$ lies in the required interval, and the companion matrix
is similar over $\R$ to $\phi(t_0)$.

On $M_\lambda=\Gamma\backslash G_\lambda$, with fiber coordinates
$(x,y,z)$, the invariant frame and its dual are
\begin{align*}
 e_1&=\pa_t,& e_2&=e^t\pa_y,&
 e_3&=e^{\lambda t}\pa_x,& e_4&=e^{-(1+\lambda)t}\pa_z,\\
 e^1&=dt,& e^2&=e^{-t}dy,&
 e^3&=e^{-\lambda t}dx,& e^4&=e^{(1+\lambda)t}dz .
\end{align*}
In particular, $[e_1,e_2]=e_2$, $[e_1,e_3]=\lambda e_3$, and
$[e_1,e_4]=-(1+\lambda)e_4$. Set $Je_1=e_2$, $Je_3=-e_4$, and
\[
   V_1=\tfrac12(e_1-\ii e_2),\qquad
   V_2=\tfrac12(e_3+\ii e_4),\qquad b=1+2\lambda .
\]
With $\varphi^1,\varphi^2$ the dual coframe, the brackets give
\begin{align*}
 [V_1,V_2]&=-\tfrac14 V_2+\tfrac b4\bar V_2,\\
 \bp V_1&=\tfrac12\bar\varphi^1\otimes V_1
             -\tfrac b4\bar\varphi^2\otimes V_2,
 &\bp V_2&=-\tfrac14\bar\varphi^1\otimes V_2,\\
 \bar N(V_1)&=b\bar\varphi^2\otimes V_2,
 &\bar N(V_2)&=-b\bar\varphi^1\otimes V_2 .
\end{align*}
In particular, $b\ne0$ implies that $N_J$ is nowhere zero.
The equation $\bp_N\xi=0$ is equivalent to
\begin{align}
 \bar V_2 f&=0,& \bar V_1 f&=-\tfrac12 f,\label{eq:solvf}\\
 \bar V_2 g&=\tfrac b4(f+\bar f),&
 \bar V_1 g&=\tfrac14(g-b\bar g).\label{eq:solvg}
\end{align}

We claim that every function $u$ with $\bar V_2u=0$ depends only on
$t$. At each fixed $t$, expand $u$ in Fourier modes on
$\R^3/P\Z^3$. A frequency $q=(q_x,q_y,q_z)\in P^{-T}\Z^3$ can occur
only if
\[
      e^{\lambda t}q_x-\ii e^{-(1+\lambda)t}q_z=0,
\]
so $q_x=q_z=0$. If such a $q$ were nonzero, then $P^Tq$ would be a
nonzero integer eigenvector of $A^T$ with eigenvalue $e^{t_0}$.
This eigenvalue would be rational and hence, as a positive eigenvalue
of an integral unimodular matrix, equal to one. This contradicts
$t_0\ne0$. The claim follows, and lattice invariance makes $u$
periodic with period $|t_0|$.

Now \eqref{eq:solvf} gives $f'=-f$, so periodicity forces $f=0$.
Applying the claim to \eqref{eq:solvg} and writing $g=u+\ii v$ gives
\[
     u'=-\lambda u,\qquad v'=(1+\lambda)v .
\]
Neither exponent vanishes. Hence $g=0$. The equations for $\bp\xi=0$
are obtained by deleting the conjugate terms in \eqref{eq:solvg}.
They again give $f=0$, followed by $g'=g/2$. We conclude that
$\hN(M_\lambda,T^{1,0}M_\lambda)$ and
$\hP(M_\lambda,T^{1,0}M_\lambda)$ both vanish.

\subsection{A one-dimensional symmetry algebra}\label{sec:odd}
Consider the solvmanifold of Fern\'andez and Gray \cite{FG}, in the
notation of \cite{CNT3}. Choose $k\ne0$ with
$e^k+e^{-k}\in\Z$ and let
$\psi(z)=\diag(e^{kz},e^{-kz})$. There is a lattice $L\subset\R^2$
with $\psi(1)L=L$. Indeed, $\psi(1)$ is similar to the companion
matrix of $r^2-(e^k+e^{-k})r+1$. Set
\[
   M(k)=\bigl((L\rtimes_\psi\Z)\backslash
              (\R^2\rtimes_\psi\R)\bigr)\times(\R/\Z).
\]
The frame
\[
   e_1=e^{kz}\pa_x,\quad e_2=e^{-kz}\pa_y,\quad
   e_3=\pa_z,\quad e_4=\pa_t
\]
has brackets $[e_1,e_3]=-ke_1$ and $[e_2,e_3]=ke_2$, with all
others zero up to skew-symmetry. Define $Je_1=e_2$, $Je_3=e_4$, and
put $V_1=(e_1-\ii e_2)/2$, $V_2=(e_3-\ii e_4)/2$. The dual coframe is
$\varphi^1=e^{-kz}dx+\ii e^{kz}dy$, $\varphi^2=dz+\ii\,dt$.
In particular,
\[
  d\varphi^1=\tfrac k2\bar\varphi^1\wedge
                       (\varphi^2+\bar\varphi^2),\qquad
  d\varphi^2=0 .
\]
Since $[V_1,V_2]=-\tfrac k2\bar V_1$, the Nijenhuis tensor is
nowhere zero. We obtain
\begin{align*}
  \bp V_1&=0,& \bp V_2&=-\tfrac k2\bar\varphi^1\otimes V_1,\\
  \bar N(V_1)&=-2k\bar\varphi^2\otimes V_1,&
  \bar N(V_2)&=2k\bar\varphi^1\otimes V_1 .
\end{align*}
Thus $\bp_N\xi=0$ becomes
\begin{equation}\label{eq:odd}
  \bp g=0,\qquad \bar V_1 f=\tfrac k2(g+\bar g),\qquad
  \bar V_2 f=-\tfrac k2\bar f .
\end{equation}
The function $g$ is constant. Averaging the middle equation over
$\R^2/L$ shows that $\RePart g=0$. Hence $\bar V_1f=0$ and ellipticity
on the same torus gives $f=f(z,t)$. Both variables now have period one.
Applying $V_2$ to the last equation and using its conjugate yields
\[
    (\pa_z^2+\pa_t^2)f=k^2 f .
\]
Integration against $\bar f$ gives $f=0$. Consequently
\[
  \hN(M(k),T^{1,0}M(k))=\R\,\ii V_2,\qquad
  \gJ=\R\,\pa_t .
\]
For $\bp\xi=0$, the corresponding equations are
$\bp g=0$, $\bar V_1 f=kg/2$, and $\bar V_2 f=0$.
Averaging gives $g=0$, so $f$ is constant. The pseudoholomorphic
fields form the complex line $\C V_1$. This proves
Theorem~\ref{thm:spaces} and shows that neither kernel need contain
the other.
\section{A Bott residue formula for real holomorphic vector fields}
\label{sec:bott}

\subsection{The local data}
Let $X\in\gJ$ on a compact almost complex manifold $(M^{2m},J)$.
Assume every zero of $X$ is nondegenerate, so the zero set $Z(X)$ is
finite, possibly empty. At $p\in Z(X)$ the derivative
\[
       A_p(v)=(\na_vX)_p
\]
is independent of the connection and invertible. Evaluating
$\Lie_XJ$ at $p$ gives $J_pA_p-A_pJ_p=0$. We regard $A_p$ as a
complex endomorphism of $(T_pM,J_p)$ or, equivalently, of $T_p^{1,0}M$.
For a symmetric homogeneous polynomial $P$ of degree $d\le m$ define
\[
  \operatorname{Res}_p(P,X)
       =\frac{P(\lambda_{p,1},\ldots,\lambda_{p,m})}
                    {\lambda_{p,1}\cdots\lambda_{p,m}},
\]
where the eigenvalues of $A_p$ are counted with algebraic multiplicity.
The denominator is the complex determinant. No diagonalizability
assumption is required.

Write $P$ as a polynomial in the elementary symmetric functions. Replacing
the $j$th elementary symmetric function by $c_j(\Tc)$ defines $P(\Tc)$.
Set
\[
 C_P(M,J)=
 \begin{cases}
   \langle P(\Tc),[M]\rangle & d=m,\\
   0 & d<m .
 \end{cases}
\]
For any connection $\na$ we use the curvature convention
$F^\na(U,V)=[\na_U,\na_V]-\na_{[U,V]}$ and the Chern--Weil
normalization $\det(\id+\ii F^\na/(2\pi))$.

\subsection{A connection on the complement of the zeros}
Choose an almost Hermitian metric $g$ and let $\na^c$ be the Chern
connection on $\Tc$, characterized by metric compatibility and
$(\na^c)^{0,1}=\bp$ (see Lemma~\ref{lem:chern}). On
$M^\circ=M\setminus Z(X)$ define
\begin{equation}\label{eq:eta}
  \xi=X^{1,0},\qquad
  \eta(V)=\frac{g(V,\bar\xi)}{g(\xi,\bar\xi)},\qquad
  B=\na^c_X-\Lie_X .
\end{equation}
Here $\Lie_XU=[X,U]$ preserves $\Gamma(\Tc)$, since $\Lie_XJ=0$.
The two terms in $B$ have the same symbol, so $B$ is a smooth complex
endomorphism on all of $M$, with $B_p=A_p$ at each zero.
The $(1,0)$-form $\eta$ satisfies $\eta(X)=\eta(\xi)=1$.
Consequently
\begin{equation}\label{eq:adapted}
    \widehat\na=\na^c-\eta B,\qquad
    \widehat\na_X=\Lie_X,\qquad \widehat\na^{0,1}=\bp .
\end{equation}
This connection need not be unitary. Its curvature is
\begin{equation}\label{eq:hatF}
   \widehat F=F^c-d\eta\, B+\eta\wedge\na^c B ,
\end{equation}
where $\na^c B$ uses the induced connection on endomorphisms.

\begin{thm}[Residue formula with a curvature term]\label{thm:bott}
Under the preceding hypotheses, for every symmetric homogeneous
polynomial $P$ of degree $0\leq d\leq m$,
\begin{equation}\label{eq:bott}
 C_P(M,J)=\sum_{p\in Z(X)}\operatorname{Res}_p(P,X)
       +\left(\frac{\ii}{2\pi}\right)^m
          \int_{M^\circ} P(\widehat F)\wedge(-d\eta)^{m-d}.
\end{equation}
The value of the integral is independent of $g$.
\end{thm}

Here $P$ on endomorphisms denotes the invariant polynomial obtained
by evaluation on their eigenvalues. On endomorphism-valued two-forms
we use its symmetric polarization with exterior multiplication.
In particular, taking $d=m$ gives \eqref{eq:intro-bott}.

\subsection{The boundary integral}
We first compute the local factor, including its sign.

\begin{lem}\label{lem:sphere}
Let $A\in\operatorname{GL}(m,\C)$ and, on $\C^m\setminus\{0\}$, put
\[
  \eta_A=\frac{\sum_{j=1}^m\ov{(Az)_j}\,dz_j}{|Az|^2}.
\]
Then $(d\eta_A)^m=0$ and, with the boundary orientation,
\begin{equation}\label{eq:sphere}
  \int_{|z|=1}\eta_A\wedge(d\eta_A)^{m-1}
       =\frac{(2\pi\ii)^m}{\det_\C A}.
\end{equation}
\end{lem}

\begin{proof}
The form $d\eta_A$ has only $(2,0)$ and $(1,1)$ parts. Its $(1,1)$
part annihilates the holomorphic vector field
$\sum_j(Az)_j\pa_{z_j}$ by differentiation of $\eta_A(Az)=1$
in the antiholomorphic directions. Its $m$th power therefore vanishes,
and the same holds for $d\eta_A$ by bidegree. The integrand in
\eqref{eq:sphere} is closed, so the sphere can be replaced by the
ellipsoid $|Az|=1$.

Put $w=Az$ and $u_j=\bar w_j/|w|^2$. In the wedge product
$\eta_A\wedge(d\eta_A)^{m-1}$ there are exactly $m$ factors from
the list $dz_1,\ldots,dz_m$, the others being differentials $du_j$.
Replacing $dz$ by $A^{-1}dw$ thus contributes $(\det_\C A)^{-1}$.
The remaining integral is the one for $A=\id$. On $|w|=1$ the
form $\eta_{\id}$ restricts to $\beta=\sum_j\bar w_j\,dw_j$.
Writing $w_j=x_j+\ii y_j$ and applying Stokes' theorem gives
\[
 \int_{|w|=1}\beta\wedge(d\beta)^{m-1}
    =\int_{|w|\leq1}(d\beta)^m
    =(2\ii)^m m!\,\frac{\pi^m}{m!}=(2\pi\ii)^m .
 \qedhere
\]
\end{proof}

\begin{proof}[Proof of Theorem~\ref{thm:bott}]
We treat all degrees at once by adjoining a trivial complex line.
On $\Tc\oplus\underline{\C}$ take the block diagonal connection
$\mathcal D_0=\na^c\oplus d$ and the endomorphism
$\mathcal B=B\oplus 1$. For block diagonal arguments use the
degree-$m$ invariant polynomial
\[
              Q(H,b)=P(H)b^{m-d}.
\]
Write $Q$ also for its symmetric $m$-linear polarization, normalized by
$Q(K,\ldots,K)=Q(K)$. Let
$\mathcal D_u=\mathcal D_0-u\eta\mathcal B$ for $0\leq u\leq1$,
and denote its curvature by $\mathcal F_u$. Then
\[
  Q(\mathcal F_1)=P(\widehat F)\wedge(-d\eta)^{m-d},\qquad
  \left(\frac{\ii}{2\pi}\right)^m\int_M Q(\mathcal F_0)=C_P(M,J).
\]
For $d<m$ the second equality follows from flatness of the added line.
The Chern--Weil transgression formula gives
\begin{align}
  Q(\mathcal F_1)-Q(\mathcal F_0)&=d\mathcal T,\label{eq:trans}\\
  \mathcal T&=m\int_0^1 Q(-\eta\mathcal B,
                      \mathcal F_u,\ldots,\mathcal F_u)\,du.\notag
\end{align}
Indeed, differentiating $Q(\mathcal F_u)$ and applying the Bianchi
identity moves the covariant exterior derivative outside the invariant
polynomial.

Fix a zero $p$ and take smooth coordinates centered at $p$ whose
differential is a unitary identification of $(T_pM,J_p,g_p)$ with
$\C^m$. No holomorphic coordinate chart is needed. Write $A=A_p$.
Under the dilation $\delta_r(z)=rz$, on a fixed closed annulus around
the origin and in a smooth local frame, Taylor expansion gives
\begin{align*}
 \delta_r^*\eta&=\eta_A+O(r),&
 \delta_r^*\mathcal B&=A\oplus 1+O(r),\\
 \delta_r^*\mathcal F_u&=-u\,d\eta_A\,(A\oplus 1)+O(r).
\end{align*}
The first estimate holds in $C^1$ because $X(rz)=rAz+O(r^2)$
and $A$ is invertible. The last estimate is uniform in $u$ and
follows from \eqref{eq:hatF} with $u\eta$ in place of $\eta$.
By Lemma~\ref{lem:sphere}, the leading term of
$\delta_r^*Q(\mathcal F_1)$ vanishes. The integral of the absolute value
over $r\leq |z|\leq 2r$ is therefore $O(r)$. Summing over dyadic annuli
implies the integral is absolute convergent.

Since $m\int_0^1 u^{m-1}\,du=1$, the same expansion yields
\[
 \lim_{r\downarrow0}\int_{|z|=r}\mathcal T
   =(-1)^m P(A)\int_{|z|=1}\eta_A\wedge(d\eta_A)^{m-1}.
\]
Multiplication by $(\ii/2\pi)^m$ gives precisely $P(A)/\det_\C A$.
The boundary spheres of the punctured manifold have the opposite
orientation to the boundaries of the removed balls. Thus integration
of \eqref{eq:trans} gives the residue sum with the plus sign in
\eqref{eq:bott}. Both $C_P(M,J)$ and the local residues are independent
of the auxiliary metric, proving the last assertion.
\end{proof}

\subsection{When the curvature term vanishes}
The connection in \eqref{eq:adapted} explains two mechanisms for
localization. For every vector field $V$ on $M^\circ$,
\begin{equation}\label{eq:obs}
 \widehat F(X,V)
    =[\Lie_X,\widehat\na_V]-\widehat\na_{[X,V]}
    =(\Lie_X\widehat\na)_V,\qquad
 \iota_Xd\eta=\Lie_X\eta .
\end{equation}
The second identity follows from Cartan's formula and $\eta(X)=1$.
In particular, $\widehat F(X,\bar W)=0$ for a $(0,1)$ field $\bar W$,
since the operator \eqref{eq:bracket} is preserved by the flow of $X$.

The curvature term in \eqref{eq:bott} can now be written in a form
that displays the role of both invariance and integrability. Set
$\mathcal E=(\Lie_X\widehat\na,-\Lie_X\eta)$, using the two blocks
of $\mathcal D_1$ above. Since $\eta(X)=1$, every top-degree form
$\gamma$ satisfies $\gamma=\eta\wedge\iota_X\gamma$. Hence
\begin{equation}\label{eq:curvature-obstruction}
 Q(\mathcal F_1)
     =m\,\eta\wedge Q(\mathcal E,\mathcal F_1,\ldots,\mathcal F_1).
\end{equation}
Both $\eta$ and $\mathcal E$ have type $(1,0)$, the latter by
\eqref{eq:obs} and preservation of type by $\Lie_X$. To have bidegree
$(m,m)$, each nonzero term on the right must therefore contain at least
one $(0,2)$ curvature factor. In particular, the integrand vanishes
wherever $\mathcal E=0$ or $\mathcal F_1^{0,2}=0$.

\begin{cor}\label{cor:pure}
Suppose every point of $M^\circ$ has a neighborhood on which either
$J$ is integrable or $\Lie_Xg=0$. Then for every $P$ as in
Theorem~\ref{thm:bott},
\begin{equation}\label{eq:pure}
       C_P(M,J)=\sum_{p\in Z(X)}
                       \frac{P(A_p)}{\det_\C A_p}.
\end{equation}
In particular, this includes the holomorphic case and the case in
which the flow of $X$ has compact closure in $\Aut(M,J)$.
\end{cor}

\begin{proof}
Where the flow preserves $g$, it preserves $\na^c$ by uniqueness and
also preserves $\eta$ and $B$. Thus $\mathcal E=0$. On an integrable
open set, $\widehat F^{0,2}=0$ because $\widehat\na^{0,1}=\bp$ and
$\bp^2=0$. Also $(d\eta)^{0,2}=0$, so $\mathcal F_1^{0,2}=0$.
In either case \eqref{eq:curvature-obstruction} vanishes.
If the flow has compact closure, averaging an almost Hermitian metric
over that closure gives an invariant metric.
\end{proof}

For general $J$ the line component of $\mathcal F_1^{0,2}$ is
controlled by the Nijenhuis tensor. Indeed,
\[
  (-d\eta)^{0,2}(\bar U,\bar V)
   =\eta([\bar U,\bar V]^{1,0})
   =\tfrac14\eta\bigl(N_J(\bar U,\bar V)\bigr).
\]
The identity $\Lie_XJ=0$ alone does not give an invariant metric.
Whether the integral in \eqref{eq:bott} always vanishes for real
holomorphic fields with nondegenerate zeros remains unresolved here.

\subsection{A class of non-Killing fields}

\begin{proof}[Proof of Theorem~\ref{thm:torus}]
Let $T$ be the acting torus, with Lie algebra $\mathfrak t$. The
field $X$ is $T$-invariant, so $T$ preserves its finite zero set.
Connectedness of $T$ implies that each zero is fixed by $T$.
Conversely\rev{,} every $T$-fixed point is a zero of both $Y$ and $Z$. Thus
$Z(X)=M^T$. If $M^T$ is empty, a generator with dense flow in $T$
has no zeros, and Corollary~\ref{cor:pure} gives the assertion.

At $p\in M^T$, write $L_p(U)$ for the infinitesimal complex
representation of $U\in\mathfrak t$ on $T_p^{1,0}M$. Extend $L_p$
complex linearly to $\mathfrak t_{\C}$. Identifying generators with
their Lie algebra elements, we have
\[
   A_p=L_p(Y)+\ii L_p(Z)=L_p(Y+\ii Z).
\]
Indeed, the term involving the derivative of $J$ in $d(JZ)_p$
vanishes because $Z_p=0$. In particular, no tangent weight at $p$
is zero.

For a real $U$ generating a dense subgroup of $T$, the zero set of
its vector field is $M^T$ and the eigenvalues of $L_p(U)$ are all
nonzero. By Corollary~\ref{cor:pure},
\[
   \sum_{p\in M^T}\frac{P(L_p(U))}{\det_\C L_p(U)}=C_P(M,J).
\]
Clearing denominators gives a polynomial identity on a dense subset
of $\mathfrak t$, hence on $\mathfrak t$ and on its complexification.
Substitution of $Y+\ii Z$ is legitimate by nondegeneracy. This proves
both degree statements.
\end{proof}

\begin{exam}\label{ex:nonkilling}
Let $S^2$ carry its standard complex structure $j$, height function
$h$, and rotations about the vertical axis. For $s\in\R$ let $F_s$
rotate each point $q$ through \rev{an} angle $s h(q)$ about this axis, and put
$j_s=F_s^*j$. These diffeomorphisms are smooth at both poles and
commute with the rotations. Define an almost complex structure on
$N=S^2\times S^2$ by
\[
           J_N(p,q)=j_p\oplus(j_{h(p)})_q .
\]
It is invariant under the two circle rotations. To see that it is
nonintegrable, use longitude and height coordinates $(\theta,h)$ away
from the poles. There $F_s(\theta,h)=(\theta+sh,h)$, so the derivative
of $j_s$ at $s=0$ is the commutator of $j$ with the nonzero shear
$\pa_h\mapsto\pa_\theta$, $\pa_\theta\mapsto0$. This commutator is
nonzero, since a complex-linear endomorphism of a complex line cannot
be nonzero and nilpotent. At an equatorial point of the first sphere
choose a vector $U$ with $dh(U)=1$ and $dh(jU)=0$. For a vector $V$
on the second sphere, \eqref{eq:nijenhuis} gives
\[
       N_{J_N}(U,V)=j\left(\left.\frac{d}{ds}\right|_{s=0}j_s\right)V ,
\]
which is nonzero for a suitable $V$.

Now take $M=\C P^1\times N$ with the product almost complex structure.
Let $Z$ generate the rotation $z\mapsto e^{\ii t}z$ on $\C P^1$,
and let $Y$ rotate both spheres of $N$ at unit speed. Then $JZ$
generates $z\mapsto e^{-t}z$, so $X=Y+JZ$ is real holomorphic.
There are eight zeros. Their eigenvalue triples are
$(\pm1,\pm\ii,\pm\ii)$, with all sign choices, since the rotations
have opposite tangent weights at the two poles of each sphere.
The nonzero real eigenvalue rules out \rev{a metric for which $X$ is Killing}.
For $P=(x_1+x_2+x_3)^3$, summation over signs cancels every term
except $6x_1x_2x_3$ in the numerator. Theorem~\ref{thm:torus} gives
$\langle c_1^3,[M]\rangle=48$.
\end{exam}

\subsection{Consequences for the zero set}
\begin{cor}\label{cor:euler}
For any real holomorphic field with nondegenerate zeros on a compact
almost complex manifold,
\[
           \# Z(X)=\langle c_m(\Tc),[M]\rangle=\chi(M).
\]
If \eqref{eq:pure} holds for all $P$ of degree at most $m$, then $X$
cannot have exactly one zero. \rev{Under the same hypothesis, if $X$ has no zeros}, all Chern numbers
of $M$ vanish.
\end{cor}
\begin{proof}
At each zero, $\det_\R A_p=|\det_\C A_p|^2>0$, so the local index is
one. The Poincar\'e--Hopf theorem gives the first assertion. For the
second, apply \eqref{eq:pure} to $P=1$ and use $m>0$. The last
assertion follows by taking the monomials in the elementary symmetric
functions of weighted degree $m$.
\end{proof}

In particular, the integral in \eqref{eq:bott} always vanishes for
$P=x_1\cdots x_m$. In complex dimension two, when \eqref{eq:pure}
holds, the other Chern number is given by
\[
        \langle c_1^2,[M]\rangle=
        \sum_{p\in Z(X)}
           \frac{(\lambda_{p,1}+\lambda_{p,2})^2}
                         {\lambda_{p,1}\lambda_{p,2}} .
\]

\section{A Bochner formula and a vanishing theorem}\label{sec:bochner}

Let $(M^{2m},J,g)$ be almost Hermitian, with fundamental form
$\omega(U,V)=g(JU,V)$ and volume form $dV_g=\omega^m/m!$. In a unitary
coframe $\theta^1,\ldots,\theta^m$ we have
$\omega=\ii\sum_j\theta^j\wedge\bar\theta^j$. We write
$L=\omega\wedge\cdot$ and $\Lambda=L^*$. In particular,
$\ii\Lambda(\theta^j\wedge\bar\theta^k)=\delta_{jk}$.

\subsection{Metric connections and forms}
Let $(E,h)$ be a Hermitian vector bundle with a pseudoholomorphic
structure $\bp_E$. The following result is from Lemma 3.3 in \cite{CZ1}.

\begin{lem}\label{lem:chern}
There is a unique metric connection $\na^E$ on $E$ with
$(\na^E)^{0,1}=\bp_E$.
\end{lem}

We call $\na^E$ the Chern connection of $(E,h,\bp_E)$ and write
$\pa_E=(\na^E)^{1,0}$. For $E=\Tc$ and the operator
\eqref{eq:bracket}, the resulting connection $\na^c$ extends by
conjugation to a real Hermitian connection on $TM$. Its torsion $T$
satisfies $T(U,\bar V)=0$ for $U,V\in\Gamma(\Tc)$, directly from
\eqref{eq:bracket}. This is the mixed torsion condition used in
Section~\ref{sec:sd}.

We use the same symbols $\pa_E,\bp_E$ for the corresponding components
of the covariant exterior derivative. For a scalar $k$-form $\alpha$,
\[
 \pa_E(\alpha\otimes u)=\pa\alpha\otimes u+
                         (-1)^k\alpha\wedge\pa_Eu
\]
and similarly for $\bp_E$. Thus, if $S_E=\pa_E\bp_E+\bp_E\pa_E$,
\begin{equation}\label{eq:SE}
 S_E(\alpha\otimes u)=(\pa\bp+\bp\pa)\alpha\otimes u
                  +\alpha\wedge (F^E)^{1,1}u .
\end{equation}
On sections $S_Eu=(F^E)^{1,1}u$. On higher-degree forms the first
term in \eqref{eq:SE} need not vanish.

For $E$-valued forms define the sesquilinear pairing by
$\{\alpha\otimes u,\beta\otimes v\}=\alpha\wedge\bar\beta\,h(u,v)$.
Metric compatibility gives
\begin{equation}\label{eq:product}
 \pa\{\varphi,\psi\}
   =\{\pa_E\varphi,\psi\}+(-1)^k\{\varphi,\bp_E\psi\}
\end{equation}
when $\varphi$ has total degree $k$. The analogous identity holds with
$\pa$ and $\bp$ interchanged. Both follow by taking components of the
product rule for the covariant exterior derivative.

\subsection{The section identity}
For a unitary frame $e_1,\ldots,e_m$ of $\Tc$ put
\[
  K_E=\ii\Lambda F^E=\sum_{j=1}^m F^E(e_j,\bar e_j),\qquad
  \mathcal L_g u=\ii\Lambda\pa\bp u.
\]
The endomorphism $K_E$ is Hermitian. The real scalar operator
$\mathcal L_g$ is elliptic, with the sign for which
$\mathcal L_g u\leq0$ at a local maximum of a real function $u$.

\begin{prop}\label{prop:bochner}
For every section $u$ satisfying $\bp_Eu=0$,
\begin{equation}\label{eq:bochner}
          \mathcal L_g|u|_h^2
             =|\pa_Eu|^2-h(K_Eu,u).
\end{equation}
\end{prop}
\begin{proof}
Write $f=h(u,u)$ and let $Z,W$ be arbitrary local fields of type $(1,0)$. Write $\nabla=\nabla^E$ in short.
Metric compatibility gives, for any complex vector field $V$,
\[
 Vh(s,t)=h(\nabla_Vs,t)+h(s,\nabla_{\bar V}t).
\]
Since $\nabla_{\bar Z}u=\nabla_{\bar W}u=0$, we obtain
\[
 Zf=h(\nabla_Zu,u),\qquad
 \bar W(Zf)=h(\nabla_{\bar W}\nabla_Zu,u)+h(\nabla_Zu,\nabla_Wu).
\]
On functions,
$\pa\bp f=-\bp\pa f$, even if $J$ is nonintegrable. Hence
\begin{align*}
 (\pa\bp f)(Z,\bar W)
  &=(\bp\pa f)(\bar W,Z)=d(\pa f)(\bar W,Z)\\
  &=\bar W(Zf)-(\pa f)([\bar W,Z]).
\end{align*}
Here $\pa f(\bar W)=0$. The bracket can have both types, but
\[
 (\pa f)([\bar W,Z])=h(\nabla_{[\bar W,Z]^{1,0}}u,u)
                    =h(\nabla_{[\bar W,Z]}u,u),
\]
since $\nabla^{0,1}u=0$. As $\nabla_Z\nabla_{\bar W}u=0$, the curvature convention yields
\[
 D_{\bar W}\nabla_Zu-\nabla_{[\bar W,Z]}u
    =F^E(\bar W,Z)u=-F^E(Z,\bar W)u.
\]
Substitution gives the stronger, uncontracted identity
\begin{equation*}
 (\pa\bp |u|_h^2)(Z,\bar W)
  =h(\nabla_Zu,\nabla_Wu)-h(F^E(Z,\bar W)u,u).
\end{equation*}
So we have $
 \pa\bp|u|_h^2
    =\{\pa_Eu,\pa_Eu\}-\{(F^E)^{1,1}u,u\}.
$
Contraction with $\ii\Lambda$ proves \eqref{eq:bochner}.
\end{proof}

\begin{proof}[Proof of Theorem~\ref{thm:vanish}]
If $K_E\leq0$, the right-hand side of \eqref{eq:bochner} is
nonnegative. The strong maximum principle on compact $M$ implies that
$|u|_h^2$ is constant. Both terms on the right must vanish separately,
so $\pa_Eu=0$ and $\na^Eu=0$. If $K_E$ is negative definite at $p$,
then $h(K_Eu,u)(p)=0$ forces $u(p)=0$. Parallelism gives $u\equiv0$.
For $E=\Tc$ with its induced metric, the second Chern--Ricci tensor is
\[
  \Ric^{(2)}(U,\bar V)
    =\sum_{j=1}^m g\bigl(F^c(e_j,\bar e_j)U,\bar V\bigr)
    =h(K_{\Tc}U,V).
\]
The tangent bundle assertion follows.
\end{proof}
Recall for a Hermitian matrix $A$ with eigenvalues
$\lambda_1\leq\cdots\leq\lambda_r$. For $1\leq p\leq r$, we say
that $A$ is \emph{$p$-nonnegative} (resp.\ \emph{$p$-positive},
\emph{$p$-negative}, \emph{$p$-nonpositive}) if
\[
\lambda_{i_1}+\cdots+\lambda_{i_p}\geq 0
\quad (\text{resp. } >0,\ <0,\ \leq 0)
\]
for any $1\leq i_1<i_2<\cdots<i_p\leq r$. Applying similar techniques with Theorem ~\ref{thm:vanish}, we have the following.
\begin{cor}
Let \((E,h,\bar\partial_E)\) be a pseudoholomorphic Hermitian vector bundle of rank \(r\) over a compact connected almost Hermitian manifold. Suppose that \(K_E\) is \(p\)-nonpositive everywhere and \(p\)-negative at some point. Then
\[
H_{\bar\partial_E}^{0}(M,\Lambda^qE)=0,
\qquad p\leq q\leq r.
\]
\end{cor}
\subsection{The commutator identity}
To describe the role of torsion, put
$\tau=[\Lambda,[\pa,L]]$ and
$\bar\tau=[\Lambda,[\bp,L]]$. These are zeroth-order operators acting
on the form factor. All adjoints below are formal adjoints for the
Hermitian $L^2$ inner product. For a differential operator $D$ we write
$\Delta_D=DD^*+D^*D$.

\begin{prop}\label{prop:comm}
On $E$-valued forms we have
\begin{align}
 [\Lambda,\pa_E]&=\ii(\bp_E^*+\bar\tau^*),&
 [\Lambda,\bp_E]&=-\ii(\pa_E^*+\tau^*),\label{eq:comm}\\
 [\bp_E^*,L]&=\ii(\pa_E+\tau),&
 [\pa_E^*,L]&=-\ii(\bp_E+\bar\tau).\notag
\end{align}
Consequently,
\begin{equation}\label{eq:laplacians}
\begin{aligned}
 \Delta_{\bp_E}={}&\Delta_{\pa_E}+\ii[S_E,\Lambda]\\
 &+\pa_E\tau^*+\tau^*\pa_E
    -\bp_E\bar\tau^*-\bar\tau^*\bp_E .
\end{aligned}
\end{equation}
\end{prop}

\begin{proof}
For scalar forms the first line follows by bidegree from the
almost Hermitian commutator identities of Fern\'andez and Hosmer
\cite[Corollary~1]{FH}. See also Cirici and Wilson \cite{CW1,CWid}.
At a given point choose a unitary frame of $E$ in which the connection
matrix vanishes at that point. Each first-order identity then acts
componentwise, which proves \eqref{eq:comm}. Taking adjoints gives the
second line. Substituting the first line into the two Laplacians and
collecting terms gives \eqref{eq:laplacians}.
\end{proof}

\begin{cor}\label{cor:gaud}
If $M$ is compact and $\pa\bp\omega^{m-1}=0$, then each
pseudoholomorphic section $u$ satisfies
\[
       \|\pa_Eu\|_{L^2}^2=\int_M h(K_Eu,u)\dvol .
\]
\end{cor}
\begin{proof}
For a smooth function $f$ the trace identity and two integrations by
parts give
\[
 \int_M \mathcal L_g f\dvol
  =\frac{\ii}{(m-1)!}\int_M\pa\bp f\wedge\omega^{m-1}
  =\frac{\ii}{(m-1)!}\int_M f\,\pa\bp\omega^{m-1}=0 .
\]
The components of $d$ of bidegrees $(2,-1)$ and $(-1,2)$ do not
contribute to these integrals by degree. Apply this to $f=|u|_h^2$
in \eqref{eq:bochner}.
\end{proof}

The Gauduchon condition in Corollary~\ref{cor:gaud} concerns the
integrated identity. The pointwise argument for
Theorem~\ref{thm:vanish} requires no condition on $d\omega$.
In particular, under the strict curvature hypothesis the symmetry
algebra $\gJ$ contains no nonzero $X$ for which $JX$ is also a
symmetry, by Proposition~\ref{t3.1}.

\section{Holomorphic sectional curvature and self-duality}\label{sec:sd}

Let $(M^4,J,g)$ be almost Hermitian, oriented by $\omega^2$.
We use the family \rev{\eqref{eq:family}}. The Lichnerowicz connection
$\na^\ell$ is given on $\Tc$ by
$\na^\ell_U V=(\na^\LC_U V)^{1,0}$ and on $\Tb$ by conjugation.
Thus $\na^1=\na^c$ and $\na^0=\na^\ell$. In the integrable case
$\na^{-1}$ is the Strominger--Bismut connection. All $D^t_s$ are
metric connections, although they need not preserve $J$.

For a metric connection $D$ write
$R^D(U,V,W,Z)=g(F^D(U,V)W,Z)$. Its holomorphic sectional curvature
on a complex line with real unit vector $x$ is
\[
   H_D(x)=R^D(x,Jx,Jx,x)=R^D(U,\bar U,U,\bar U),
   \qquad U=\frac{x-\ii Jx}{\sqrt2}.
\]
This depends only on the line. We also write $H_D(U)$ for the same
quantity. Pointwise constancy means that $H_D$ is independent of the
line at each point. Its value may vary with the point.

\subsection{Changing the connection}
The following observation isolates the part of $H_D$ that changes as
$(t,s)$ varies.

\begin{lem}\label{lem:quadratic}
At each $p\in M$ there is a Hermitian form $q$ on $T_p^{1,0}M$ such
that, for every unit vector $U\in T_p^{1,0}M$,
\begin{equation}\label{eq:quadratic}
          H_{D^t_s}(U)-H_{\na^\LC}(U)=q(U,\bar U).
\end{equation}
In particular, the sum of the two differences over an orthonormal
complex basis is independent of the basis.
\end{lem}

\begin{proof}
Write $A=\na^\LC-\na^c=B+C$, where $B$ preserves type and $C$
interchanges the two types. Thus $B=\na^\ell-\na^c$, and
\[
   D^t_s=\na^c+aB+sC,\qquad a=1-t(1-s).
\]
Both $B$ and $C$ are skew-adjoint for real arguments.
Let $T$ be the torsion of $\na^c$, and abbreviate
$T(U,V,W)=g(T(U,V),W)$. Since $\na^\LC$ is torsion free and both
connections are metric,
\begin{equation}\label{eq:contorsion}
 2g(A_UV,W)=-T(U,V,W)+T(V,W,U)-T(W,U,V).
\end{equation}
For $U,V$ of type $(1,0)$, the identity $T(U,\bar V)=0$ gives
\begin{align}
 B_UU&=0,&
 2g(B_{\bar U}U,\bar V)&=T(\bar U,\bar V,U),\notag\\
 g(C_UU,V)&=T(U,V,U),&
 2g(C_{\bar U}U,V)&=T(U,V,\bar U).\label{eq:components}
\end{align}
In particular $\lvert B_{\bar U}U\rvert=\lvert C_{\bar U}U\rvert$.

For $K=aB+sC$ the curvature of $\na^c+K$ is
\[
 F^c(U,V)+(\na^c_U K)_V-(\na^c_V K)_U
              +K_{T(U,V)}+[K_U,K_V].
\]
Take $V=\bar U$, act on $U$, and pair with $\bar U$.
The torsion term is zero. Both derivative terms vanish as well.
Indeed, extend $U$ locally with $\na^c U=0$ at $p$ and differentiate
the identities
$g(K_UU,\bar U)=g(K_{\bar U}U,\bar U)=0$,
which follow from \eqref{eq:components} and type. Skew-adjointness
gives
\[
 g([K_U,K_{\bar U}]U,\bar U)
       =|K_UU|^2-|K_{\bar U}U|^2 .
\]
The images under $B$ and $C$ are orthogonal for the Hermitian norm.
Subtracting the Levi-Civita case $a=s=1$ therefore gives
\begin{equation}\label{eq:secchange}
 H_{D^t_s}(U)-H_{\na^\LC}(U)
    =(s^2-1)|C_UU|^2+(2-a^2-s^2)|B_{\bar U}U|^2 .
\end{equation}

Choose a unitary basis $e_1,e_2$ at $p$ and put $W=T(e_1,e_2)$.
If $U=u_1e_1+u_2e_2$, then $T(U,e_1)=-u_2 W$ and
$T(U,e_2)=u_1 W$. Using $|u_1|^2+|u_2|^2=1$ in
\eqref{eq:components}, we obtain
\[
 |C_UU|^2=|g(W,U)|^2,\qquad
 |B_{\bar U}U|^2=\tfrac14|g(W,\bar U)|^2 .
\]
Each expression is the square of the absolute value of a linear or
conjugate-linear functional of $U$. Hence the right-hand side of
\eqref{eq:secchange} is the restriction of a Hermitian quadratic form
to the unit sphere. Its sum over a unitary basis is its trace.
\end{proof}

\subsection{Complementary complex lines}
Identify tangent bivectors and two-forms by $g$. Let
$\mathcal R$ be the Riemannian curvature operator defined by
\[
  \langle\mathcal R(x\wedge y),z\wedge w\rangle
           =-R^{\na^\LC}(x,y,z,w).
\]
The Hodge star splits $\Lambda^2$ into $\Lambda^+\oplus\Lambda^-$.
If $\pi_-$ denotes projection onto $\Lambda^-$, the curvature
decomposition in dimension four gives
\begin{equation}\label{eq:weyl}
   \pi_-\mathcal R|_{\Lambda^-}
            =\mathcal W_-+\frac{\operatorname{scal}_g}{12}\id_{\Lambda^-}.
\end{equation}
Here $\mathcal W_-$ is the trace-free anti-self-dual Weyl operator
\cite{Be}. The metric is self-dual precisely when $\mathcal W_-=0$.

\begin{proof}[Proof of Theorem~\ref{t1.6}]
Fix $p$ and a unit real vector $x\in T_pM$. The oriented unit
bivector $\alpha=x\wedge Jx$ and the bivector $\alpha'$ of its
orthogonal complex line satisfy
\[
    \alpha=\frac{\omega}{2}+\frac{\sigma}{\sqrt2},\qquad
    \alpha'=\frac{\omega}{2}-\frac{\sigma}{\sqrt2},
        \qquad \sigma\in\Lambda^-,\quad|\sigma|=1 .
\]
Indeed, $*\alpha=\alpha'$ and $\alpha+\alpha'=\omega$. Conversely,
every unit $\sigma\in\Lambda^-$ occurs in this way. The two-form
$\omega/2+\sigma/\sqrt2$ has norm one and square zero, hence is a
simple unit bivector. Its inner product with $\omega$ is one, so its
oriented plane is a complex line.

By hypothesis the sum of the two $D^t_s$ holomorphic sectional
curvatures is independent of this pair of lines. Lemma~\ref{lem:quadratic}
shows that the corresponding Levi-Civita sum is also independent of
the pair. On expanding the sum we obtain
\begin{align*}
 \langle\mathcal R\alpha,\alpha\rangle+
 \langle\mathcal R\alpha',\alpha'\rangle
   &=\tfrac12\langle\mathcal R\omega,\omega\rangle+
                               \langle\mathcal R\sigma,\sigma\rangle\\
   &=\tfrac12\langle\mathcal R\omega,\omega\rangle+
     \tfrac1{12}\operatorname{scal}_g+
                               \langle\mathcal W_-\sigma,\sigma\rangle .
\end{align*}
It follows that the quadratic form of $\mathcal W_-$ is constant on
the unit sphere of $\Lambda^-$. The operator is symmetric, so it is
a scalar multiple of the identity. Its trace is zero, which forces
$\mathcal W_-=0$ at $p$. Since $p$ was arbitrary, $g$ is self-dual.
\end{proof}

\noindent\textbf{Acknowlegements.} 
The first author is supported by the National Natural Science
Foundation of China (grant 11901530) and the Zhejiang Provincial
Natural Science Foundation of China (grant LZYQ25A010001).
The authors would like to thank Professors Kefeng Liu,
Lei Ni, Chiung-Jue Anna Sung, Jiaping Wang, and Fangyang Zheng for
many helpful discussions.\\

\noindent\textbf{AI Declaration.} 
The authors completed the main part of this work a few years ago, including the proof of the finite-dimensionality of the spaces of real holomorphic vector fields, the computations in explicit examples, and the proof of the vanishing theorem. In preparing the current version, ChatGPT was used to improve the exposition, refine the mathematical writing, and help finalize the manuscript. The authors verified and completed all mathematical arguments and take full responsibility for the final manuscript.

\end{document}